\documentclass[12pt,a4paper]{amsart}
\usepackage[margin=2.6cm]{geometry}
\usepackage{amsmath,amssymb,amsthm,mathtools,enumitem}
\usepackage{xcolor}
\usepackage[colorlinks=true,linkcolor=blue!50!black,citecolor=blue!50!black,urlcolor=blue!50!black]{hyperref}

\numberwithin{equation}{section}
\newtheorem{theorem}{Theorem}[section]
\newtheorem{lemma}[theorem]{Lemma}
\newtheorem{proposition}[theorem]{Proposition}
\newtheorem{corollary}[theorem]{Corollary}
\theoremstyle{remark}
\newtheorem{remark}[theorem]{Remark}

\newcommand{\D}{\mathbb{D}}
\newcommand{\T}{\mathbb{T}}

\newcommand{\abs}[1]{\lvert #1\rvert}
\newcommand{\norm}[1]{\lVert #1\rVert}

\title[Composition operators with inner symbols on $\ell^p_A$]{Composition operators with inner symbols\\ on the spaces $\ell^p_A$}

\author[H. Bahajji-El Idrissi]{Hafid Bahajji-El Idrissi}
\address{Laboratory of Mathematical Analysis and Applications, \'Ecole Normale Sup\'erieure de Rabat, Mohammed V University in Rabat, Rabat, Morocco}
\email{bahajjielidrissihafid@gmail.com}

\author[H. El Azhar]{Hamza El Azhar}
\address{Department of Mathematics, Faculty of Sciences, Chouaib Doukkali University, El Jadida, Morocco}
\email{el-azhar.h@ucd.ac.ma}

\author[Y. Omari]{Youssef Omari}
\address{LAGA, Faculty of Sciences, Ibn Tofail University, Kenitra, Morocco}
\email{youssef.omari@uit.ac.ma \& omariysf@gmail.com}


\begin{document}
\emergencystretch=3em

\begin{abstract}
Let $\ell^p_A$ be the space of analytic functions on the unit disc whose Taylor coefficients lie in $\ell^p$, and let $\Theta$ be an inner function which is not of the form $\lambda z^m$. We show that the composition operator $C_\Theta f=f\circ \Theta$ is unbounded on $\ell^p_A$ for every $1\le p<2$, with no further assumption on $\Theta$, and for every $2<p\le\infty$ as soon as $\Theta$ has a finite angular derivative on a set of positive measure. In the latter case $C_\Theta$ maps $\ell^p_A$ boundedly into $\ell^q_A$ if and only if $1\le p\le2\le q\le\infty$; this extends to a large class of inner functions the characterization known for finite Blaschke products. We also construct two Blaschke products with no finite angular derivative at any point of the circle; for one of them the composition operator is bounded on $\ell^p_A$ for every $p\ge2$, and even compact for $p>2$, for the other it is unbounded on $\ell^p_A$ for every $p\ne2$.
\end{abstract}

\maketitle

\section{Introduction and results}

The composition operators $C_\varphi f=f\circ\varphi$ induced by analytic self-maps $\varphi$ of the unit disc are well understood on Hilbert spaces whose norm is given by an integral, such as the Hardy, Bergman and Dirichlet spaces; see \cite{CM,Shapiro}. On the Beurling--Sobolev spaces $\ell^p_A$, whose norm is the $\ell^p$ norm of the Taylor coefficients, the situation is very different as soon as $p\ne2$: there is no integral formula for the norm, Littlewood's subordination principle is not available, and boundedness of $C_\varphi$ becomes a question about the Fourier coefficients of the powers $\varphi^n$. The function theory of $\ell^p_A$ is itself very different from that of $H^2$; we refer to the monograph \cite{CMR} and to \cite{CMR1,CD2,ACP} for some recent results. In this paper we answer this question for a large class of inner symbols, and we show that for $1\le p<2$ the answer is the same for every inner function.

Let $\D$ be the open unit disc, $\T=\partial\D$, and $m$ the normalized Lebesgue measure on $\T$. For $g\in L^1(\T)$ and a finite Borel measure $\nu$ on $\T$, the Fourier coefficients are
\[
  \hat g(k)=\int_\T g(\zeta)\,\bar\zeta^{\,k}\,dm(\zeta),\qquad \hat\nu(k)=\int_\T\bar\zeta^{\,k}\,d\nu(\zeta), \quad k\in\mathbb Z.
\]
For $1\le p<\infty$ and a sequence $x=(x_k)$ we write $\norm x_{\ell^p}=\left(\sum_k\abs{x_k}^p\right)^{1/p}$ and $\norm x_{\ell^\infty}=\sup_k\abs{x_k}$, and $p'$ denotes the conjugate exponent, $\frac1p+\frac1{p'}=1$. For $1\le p\le\infty$,
\[
  \ell^p_A=\Big\{f(z)=\sum_{k\ge0}\hat f(k)z^k \text{ analytic in } \D:\ \norm f_p:=\norm{(\hat f(k))_{k\ge0}}_{\ell^p}<\infty\Big\},
\]
the (unweighted) Beurling--Sobolev spaces. Thus $\ell^1_A$ is the analytic Wiener algebra and $\ell^2_A=H^2$ is the Hardy space; for $f\in H^2$, $\hat f(k)$ is both the $k$-th Taylor coefficient of $f$ and the $k$-th Fourier coefficient of its boundary function. $H^\infty$ is the algebra of bounded analytic functions on $\D$. An \emph{inner function} is a function $\Theta\in H^\infty$ whose radial limits satisfy $\abs{\Theta(\zeta)}=1$ for a.e.\ $\zeta\in\T$; unimodular constants are regarded as inner. 
For $a\in\D$ we put
\[
  \varphi_a(z)=\frac{a-z}{1-\bar az},\quad z\in\D .
\]
If $\Lambda=(a_n)\subset\D$ satisfies $\sum_n(1-\abs{a_n})<\infty$, the associated \emph{Blaschke product} is
\[
  B_\Lambda(z)=\prod_n\frac{\abs{a_n}}{a_n}\,\varphi_{a_n}(z),\quad z\in\D,
\]
with the convention $\frac{\abs{a_n}}{a_n}=-1$ when $a_n=0$. Every Blaschke product is an inner function, and every inner function is, up to a unimodular constant, the product of a Blaschke product and a singular inner function
\[
  S_\mu(z)=\exp\Big(-\int_\T\frac{\zeta+z}{\zeta-z}\,d\mu(\zeta)\Big),\quad z\in\D,
\]
where $\mu$ is a singular non-negative measure with respect to $m$; see \cite{Duren,Garnett,Nik,M}. An inner function $\Theta$ has a \emph{finite angular derivative} at $\zeta\in\T$ (in the sense of Carath\'eodory) if $\Theta$ and $\Theta'$ have non-tangential limits at $\zeta$ with $\abs{\Theta(\zeta)}=1$. By Carath\'eodory's theorem \cite[Thm.~4.8]{M} this happens if and only if
\begin{equation}\label{eq:liminf}
  \abs{\Theta'(\zeta)}:=\liminf_{z\to\zeta}\frac{1-\abs{\Theta(z)}}{1-\abs z}<\infty ,
\end{equation}
and then $\abs{\Theta'(\zeta)}$ is the modulus of the angular derivative. We use \eqref{eq:liminf} as a definition of $\abs{\Theta'(\zeta)}\in(0,\infty]$ at every $\zeta\in\T$, with the convention $1/\infty=0$.

For an analytic self-map $\varphi$ of $\D$ and $1\le p,q\le\infty$ we say that $C_\varphi$ is \emph{bounded from $\ell^p_A$ to $\ell^q_A$} if there is $C<\infty$ such that $\norm{f\circ\varphi}_q\le C\norm f_p$ for every polynomial $f$, and we denote by $\norm{C_\varphi}_{\ell^p_A\to\ell^q_A}$ the best constant. Since $C_\varphi z^n=\varphi^n$ and $\norm{z^n}_p=1$,
\begin{equation}\label{eq:nec}
  \norm{C_\varphi}_{\ell^p_A\to\ell^q_A}\ \ge\ \sup_{n\ge0}\norm{\varphi^n}_q .
\end{equation}
Throughout, \emph{$\lambda z^m$} stands for a function $z\mapsto\lambda z^m$ with $\abs\lambda=1$ and an integer $m\ge0$.

For the weighted spaces $\ell^2_A(w)$, Zorboska asked for which weights every composition operator is bounded on $\ell^2_A(w)$ \cite{Zorboska}; Lef\`evre, Li, Queff\'elec and Rodr\'iguez-Piazza answered this question \cite{LLQR1}, and showed in \cite{LLQR2} that for $p\ne2$ no automorphism of $\D$ other than a rotation induces a bounded composition operator on $\ell^p_A(w)$.

For $p=1$, $C_\varphi$ is an endomorphism of the Banach algebra $\ell^1_A$, and the problem belongs to the theory of homomorphisms of convolution algebras. For the group algebra $\ell^1(\mathbb Z)$, that is, the Wiener algebra $A(\T)$, the Beurling--Helson theorem \cite{BH} shows that a continuous change of variable $\phi$ of $\T$ acts boundedly only when $\phi$ is affine, and the homomorphisms from $L^1(G)$ into the measure algebra $M(H)$ of locally compact abelian groups $G,H$ are described in terms of piecewise affine maps; see \cite[Ch.~4]{Rudin} and\cite{Kahane}. These results concern group algebras and do not apply directly to the semigroup algebra $\ell^1_A=\ell^1(\mathbb Z_+)$; for the latter, Newman characterized the symbols, holomorphic in a neighbourhood of $\overline\D$, for which $C_\varphi$ is bounded on $\ell^1_A$ \cite{Newman}.

A second line of research concerns symbols that are holomorphic in a neighbourhood of $\overline\D$. Blyudze and Shimorin characterized those for which $C_\varphi$ maps $\ell^1_A$ into $\ell^p_A$ \cite{BS}, that is, by \eqref{eq:nec}, for which $\sup_n\norm{\varphi^n}_p<\infty$. Estimates of the norms $\norm{\varphi^n}_p$ go back to Beurling and Helson \cite{BH}, Kahane \cite{Kahane56,Kahane} and Hedstrom \cite{Hedstrom}; for inner $\varphi$ the Beurling--Helson theorem gives $\sup_n\norm{\varphi^n}_1=\infty$ unless $\varphi=\lambda z^m$. For powers of a Blaschke factor and of finite Blaschke products, sharp estimates of the coefficients were obtained by Szehr and Zarouf \cite{SZ} and by Borichev, Fouchet and Zarouf \cite{BFZ1,BFZ}; see also \cite{ABZ,CEZ2} for related applications in the Wiener algebra and in Beurling--Sobolev spaces. Building on these estimates and on a uniform stationary phase method, Charpentier and Zarouf \cite{CZ} recently gave a complete description of the pairs $(p,q)$ and of the symbols $\varphi$, holomorphic in a neighbourhood of $\overline\D$, for which $C_\varphi$ is bounded from $\ell^p_A$ to $\ell^q_A$. In particular, if $B\ne\lambda z^m$ is a finite Blaschke product (see \cite{GMR2}), then
\begin{equation}\label{eq:CZ}
  C_B \text{ is bounded from } \ell^p_A \text{ to } \ell^q_A\iff 1\le p\le2\le q\le\infty,
\end{equation}
 thus $C_B$ is bounded on $\ell^p_A$ only for $p=2$. A generic version of the unboundedness, in the spirit of an old result of Hal\'asz \cite{Halasz}, is given by Charpentier, Espoullier and Zarouf \cite{CEZ}. All these methods use the analyticity of the symbol across $\T$. On the other hand, for $1<p<2$ the Beurling--Helson rigidity fails for general phases: there are non-affine continuous functions $\phi$ on $\T$, even nowhere linear $C^1$ ones, with $\sup_n\sum_k\abs{\widehat{e^{in\phi}}(k)}^p<\infty$; see Lebedev and Olevskii \cite{LO} and Lebedev \cite{Leb}. So the analytic structure of the symbol must be used. 

Our main result is the following.

\begin{theorem}\label{thm:main}
Let $\Theta$ be an inner function, $\Theta\ne\lambda z^m$.
\begin{enumerate}[label=\textup{(\alph*)}]
\item For every $1\le p<2$, $C_\Theta$ is unbounded on $\ell^p_A$. More precisely, $C_\Theta$ is unbounded from $\ell^1_A$ to $\ell^q_A$ for every $1\le q<2$.
\item If $\abs{\Theta'}<\infty$ on a set of positive measure, then for every $2<p\le\infty$, $C_\Theta$ is unbounded on $\ell^p_A$. More precisely, $C_\Theta$ is unbounded from $\ell^p_A$ to $\ell^\infty_A$.
\item For $1\le p\le2\le q\le\infty$, $C_\Theta$ is bounded from $\ell^p_A$ to $\ell^q_A$, and
\[
  \norm{C_\Theta}_{\ell^p_A\to\ell^q_A}\le\Big(\frac{1+\abs{\Theta(0)}}{1-\abs{\Theta(0)}}\Big)^{1/2}.
\]
\end{enumerate}
In particular, if $\abs{\Theta'}<\infty$ on a set of positive measure, then $C_\Theta$ is bounded from $\ell^p_A$ to $\ell^q_A$ if and only if $1\le p\le2\le q\le\infty$, and $C_\Theta$ is bounded on $\ell^p_A$ if and only if $p=2$.
\end{theorem}

For finite Blaschke products, $\abs{B'}<\infty$ everywhere on $\T$, and Theorem~\ref{thm:main} recovers \eqref{eq:CZ}, due to Charpentier and Zarouf \cite{CZ}. Their proof uses the stationary phase method, and the symbol must be holomorphic in a neighbourhood of $\overline\D$. Our proof uses no regularity of $\Theta$ on $\T$. Part~(a) holds for every inner function $\Theta\ne\lambda z^m$. For $p=1$ it is the Beurling--Helson theorem \cite{BH} for inner symbols. For $1<p<2$ the analyticity of the powers is essential, since the corresponding statement fails for real phases \cite{LO,Leb}. Part~(b) applies to infinite Blaschke products and to singular inner functions; in the unweighted case it contains the result of \cite{LLQR2} on automorphisms of $\D$. Part~(c) is classical \cite{Nordgren}.

By a theorem of Frostman \cite[Thm.~7.17]{M}, a Blaschke product whose zeros $(a_j)$ satisfy $\sum_j(1-\abs{a_j})^{1/2}<\infty$ has a finite angular derivative at almost every point of $\T$. Hence:

\begin{corollary}\label{cor:blaschke}
Let $B\ne\lambda z^m$ be a Blaschke product whose zeros $(a_j)$ satisfy $\sum_j(1-\abs{a_j})^{1/2}<\infty$. Then $C_B$ is bounded from $\ell^p_A$ to $\ell^q_A$ if and only if $1\le p\le2\le q\le\infty$. In particular, $C_B$ is unbounded on $\ell^p_A$ for every $p\in[1,\infty]\setminus\{2\}$.
\end{corollary}

In Corollary~\ref{cor:blaschke} the zeros of $B$ may accumulate at every point of $\T$, so that $B$ has no analytic continuation across any arc of $\T$. 

For a singular inner function $S_\mu$, we have by \cite[Thm.~4.15]{M}
\[
  \abs{S_\mu'(\zeta)}=2\int_\T\frac{d\mu(\xi)}{\abs{\zeta-\xi}^2},
\]
which is finite off the support of $\mu$. If $\operatorname{supp}\mu\ne\T$, the complement of $\operatorname{supp}\mu$ is a nonempty open subset of $\T$, so Theorem~\ref{thm:main} gives:

\begin{corollary}\label{cor:Inner}
Let $S_\mu$ be a singular inner function with $\operatorname{supp}\mu\ne\T$. Then $C_{S_\mu}$ is bounded from $\ell^p_A$ to $\ell^q_A$ if and only if $1\le p\le2\le q\le\infty$. In particular, $C_{S_\mu}$ is bounded on $\ell^p_A$ if and only if $p=2$.
\end{corollary}

 For an arbitrary inner function $\Theta\ne\lambda z^m$, Theorem~\ref{thm:main} settles every pair $(p,q)$ except $p>2$, $q\ge2$. In this remaining case the angular derivative alone does not decide. Let $N_\ell=2^{2^{2^\ell}}$, $\ell\ge1$, and for a sequence $(\varepsilon_\ell)$ in $(0,\frac12]$ put
\begin{equation}\label{eq:Bex}
  B(z)=z\prod_{\ell\ge1}\varphi_{1-\varepsilon_\ell}(z^{N_\ell}),\quad z\in\D.
\end{equation}

\begin{theorem}\label{thm:ex}
Let $B_1$ and $B_2$ be the functions \eqref{eq:Bex} with $\varepsilon_\ell=2^{-\ell}$ and $\varepsilon_\ell=1/N_\ell$, respectively. Then $B_1$ and $B_2$ are Blaschke products with $B_j(0)=0$ and $\abs{B_j'}=\infty$ at every point of $\T$. Moreover:
\begin{enumerate}[label=\textup{(\roman*)}]
\item $C_{B_1}$ is bounded on $\ell^p_A$ for every $2\le p\le\infty$, and compact on $\ell^p_A$ for every $2<p\le\infty$;
\item $C_{B_2}$ is unbounded from $\ell^p_A$ to $\ell^\infty_A$ for every $2<p\le\infty$.
\end{enumerate}
\end{theorem}

By Theorem~\ref{thm:main}\,(a) and (c), $C_{B_1}$ is bounded on $\ell^p_A$ if and only if $p\ge2$, while $C_{B_2}$ is bounded on $\ell^p_A$ if and only if $p=2$. Thus the hypothesis of part~(b) cannot be dropped, and both behaviours occur when $\abs{\Theta'}=\infty$ everywhere on $\T$.

More precisely, the argument of Section~\ref{sec:end}, with Theorem~\ref{thm:ex}\,(ii) in place of part~(b), shows that
\[
  C_{B_2}\ \text{is bounded from $\ell^p_A$ to $\ell^q_A$}\iff 1\le p\le2\le q\le\infty,
\]
which is the characterization \eqref{eq:CZ}. For $B_1$, Theorem~\ref{thm:ex}\,(i) and the inclusion $\ell^p_A\subset\ell^q_A$, $p\le q$, show that $C_{B_1}$ is bounded from $\ell^p_A$ to $\ell^q_A$ when $p\le2\le q$ or $2\le p\le q$. It is unbounded when $q<2$, by part~(a), and when $q=2<p$, since $C_{B_1}$ is an isometry of $\ell^2_A$. The case $2<q<p$ remains open for $B_1$.

We now describe the method. We put
\[
  c_{n,k}:=\widehat{\Theta^n}(k),\quad n,k\ge0,
\]
and 
\[
M_n:=\sup_{k\ge0}\ \abs{c_{n,k}}, \quad n\geq 0,
\]
so that $(c_{n,k})_{k\ge0}$ is the $n$-th column of the matrix of $C_\Theta$ in the basis $(z^k)_{k\ge0}$, $(c_{n,k})_{n\ge0}$ is its $k$-th row, and, by Parseval's identity,
\begin{equation}\label{eq:col}
  \sum_{k\ge0}\abs{c_{n,k}}^2=\norm{\Theta^n}_{H^2}^2=1,\qquad\text{hence } M_n\in(0,1].
\end{equation}
Part~(a) needs no hypothesis on $\Theta$ because every column has $\ell^2$ norm $1$; the question is how this mass is spread. By Parseval's identity, $M_n^2$ is controlled by an average over $h$ of the $n$-th Fourier coefficient of the distribution $\nu_h$ of $\Theta(e^{ih}\cdot)\overline \Theta$; the analyticity of $\Theta$ forces $\nu_h$ to be continuous for almost every $h$, and Wiener's lemma then gives $M_n^2\to0$ in the Ces\`aro sense (Theorem~\ref{thm:A}). Part~(b) uses the rows instead. Boundedness from $\ell^p_A$ to $\ell^\infty_A$ bounds the rows in $\ell^{p'}$ with $p'<2$, and together with the smallness of the entries this forces the average $\ell^2$ mass of the rows to vanish (Proposition~\ref{prop:rect}). The angular derivative enters through the Abel means
\[
  J(s):=\int_\T\frac{1-s^2}{1-\abs{\Theta(s\zeta)}^2}\,dm(\zeta),\quad 0<s<1,
\]
which measure the average row mass and tend to $\int_\T dm/\abs{\Theta'}$ as $s\to1$ (Lemma~\ref{lem:R}). For the inner functions with $\abs{\Theta'}=\infty$ at every point of $\T$, this limit vanishes and the argument gives nothing. For the examples of Theorem~\ref{thm:ex} we use instead the structure of the zeros: a gluing estimate for the coefficients of lacunary products, and van der Corput's lemma.

The paper is organized as follows. Section~\ref{sec:A} proves the Ces\`aro estimate for $M_n$ and part~(a), Section~\ref{sec:B} proves part~(b), Section~\ref{sec:end} completes the proof of Theorem~\ref{thm:main}, and Section~\ref{sec:ex} proves Theorem~\ref{thm:ex}.

\section{The columns}\label{sec:A}
We collect here the general facts used below. They are standard, and
we include short proofs for completeness.
\begin{lemma}[Wiener {\cite[Ch.~I, \S7]{Katz}}]\label{lem:wiener}
For every finite positive Borel measure $\nu$ on $\T$,
\[
  \lim_{N\to\infty}\frac1N\sum_{n=1}^N\abs{\hat\nu(n)}^2=\sum_{w\in\T}\nu(\{w\})^2 .
\]
\end{lemma}

Wiener's lemma is usually stated for the symmetric averages $\frac1{2N+1}\sum_{\abs n\le N}$; since $\hat\nu(-n)=\overline{\hat\nu(n)}$ for a positive measure, the one-sided averages have the same limit.

\begin{lemma}\label{lem:subseq}
Let $(b_n)$ be a bounded sequence of nonnegative numbers such that $\frac1N\sum_{n=1}^Nb_n\to0$. Then $b_{n_j}\to0$ along some increasing sequence $(n_j)$.
\end{lemma}

\begin{proof}
Otherwise there are $c>0$ and $n_0$ with $b_n\ge c$ for $n\ge n_0$, and then $$\frac1N\sum_{n\le N}b_n\ge \frac{c(N-n_0)}{N}\to c.$$
\end{proof}

\begin{lemma}\label{lem:abel}
Let $(\varepsilon_n)$ be a bounded sequence with $\frac1N\sum_{n=0}^{N}\varepsilon_n\to0$. Then
\[
  (1-x)\sum_{n\ge0}\varepsilon_nx^n\longrightarrow0,\quad x\to1^-.
\]
\end{lemma}

\begin{proof}
Put $E_N=\sum_{n=0}^N\varepsilon_n$. Summation by parts gives, for $0<x<1$,
\[
  (1-x)\sum_{n\ge0}\varepsilon_nx^n=(1-x)^2\sum_{N\ge0}E_Nx^N .
\]
Given $\eta>0$, choose $N_0$ with $\abs{E_N}\le\eta(N+1)$ for $N\ge N_0$. Since $(1-x)^2\sum_{N\ge0}(N+1)x^N=1$, the right-hand side is bounded in modulus by $(1-x)^2\sum_{N<N_0}\abs{E_N}+\eta$, whose $\limsup$ as $x\to1^-$ is $\eta$.
\end{proof}

We shall also use the elementary inequality
\begin{equation}\label{eq:elem}
  \sum_k\abs{x_k}^2\le\norm x_{\ell^\infty}^{2-r}\sum_k\abs{x_k}^r,\quad 1\le r\le2,
\end{equation}
valid for every sequence $x$, since $\abs{x_k}^2=\abs{x_k}^{2-r}\abs{x_k}^r$.

\begin{theorem}\label{thm:A}
Let $\Theta$ be an inner function, $\Theta\ne\lambda z^m$. Then
\[
  \lim_{N\to\infty}\frac1N\sum_{n=1}^{N}M_n^2=0 .
\]
Consequently there is an increasing sequence $(n_j)$ such that, for every $1\le p<2$,
\[
  \norm{\Theta^{n_j}}_{p}\ \ge\ M_{n_j}^{-(2-p)/p}\longrightarrow\infty,\quad j\to\infty.
\]
\end{theorem}
The hypothesis $\Theta\neq\lambda z^m$ cannot be dropped: if
$\Theta=\lambda z^m$ with $|\lambda|=1$, then $\Theta^n=\lambda^nz^{mn}$ has
a single non-zero coefficient, of modulus one, so that $M_n=1$ and
$\|\Theta^n\|_p=1$ for every $n$ and every $p$.
\begin{remark}\label{rem:compA}
For finite Blaschke products $B\ne\lambda z^m$, Borichev, Fouchet and Zarouf \cite{BFZ} proved that $M_n\asymp n^{-1/N}$, where $N\ge3$ is an integer depending on $B$; see also \cite{SZ,BFZ1} for a single Blaschke factor. Theorem~\ref{thm:A} gives no rate of decay, but it holds for every inner function $\Theta\ne\lambda z^m$.
\end{remark}

For $h\in\mathbb R$ put
\[
  U_h(\zeta)=\Theta(e^{ih}\zeta)\,\overline{\Theta(\zeta)},\quad \zeta\in\T,
\]
which is unimodular a.e.\ on $\T$, and let $\nu_h$ be its distribution: $$\nu_h(A)=m(\{\zeta\in\T:U_h(\zeta)\in A\})$$ for Borel sets $A\subset\T$. Then $\nu_h$ is a probability measure on $\T$ and
\begin{equation}\label{eq:Uh}
  \int_\T U_h^n\,dm=\int_\T w^n\,d\nu_h(w)=\hat\nu_h(-n),\quad n\ge0.
\end{equation}

\begin{proposition}\label{prop:atoms}
Let $\Theta$ be inner, $\Theta\ne\lambda z^m$. Then $\nu_h$ has no atoms, except for $h$ in a set which is finite modulo $2\pi$.
\end{proposition}

\begin{proof}
Suppose that $\nu_h(\{w\})>0$ for some $w\in\T$. Since $\abs{\Theta}=1$ a.e.\ on $\T$, the equality $U_h(\zeta)=w$ means $\Theta(e^{ih}\zeta)=w\Theta(\zeta)$. Hence the boundary function of
\[
  g(z)=\Theta(e^{ih}z)-w\Theta(z)\in H^\infty
\]
vanishes on a set of positive measure. Since $\log\abs g\in L^1(\T)$ for every $g\in H^\infty\setminus\{0\}$ \cite[(1.8)]{M}, we get $g\equiv0$, that is, $\hat \Theta(k)e^{ikh}=w\hat \Theta(k)$ for every $k\ge0$. If $\hat \Theta$ had only one non-zero term, $\Theta$ would be of the form $\lambda z^m$ ($\abs\lambda=1$ because $\Theta$ is inner). So $\hat \Theta(k_1)\ne0\ne\hat \Theta(k_2)$ for some $k_1\ne k_2$, and then $e^{ik_1h}=w=e^{ik_2h}$, i.e.\ $h\in\frac{2\pi}{k_1-k_2}\mathbb Z$.
\end{proof}

\begin{lemma}\label{lem:key}
Let $\Theta$ be inner. Then for every $n\ge0$,
\begin{equation}\label{eq:key}
  M_n^2\le\frac1{2\pi}\int_{-\pi}^{\pi}\Big|\int_\T U_h^n\,dm\Big|\,dh .
\end{equation}
\end{lemma}

\begin{proof}
Fix $n$. The function $z\mapsto \Theta^n(e^{ih}z)$ has Taylor coefficients $c_{n,k}e^{ikh}$; by Parseval's identity and \eqref{eq:Uh},
\[
  \Phi_n(h):=\int_\T \Theta^n(e^{ih}\zeta)\,\overline{\Theta^n(\zeta)}\,dm(\zeta)=\sum_{k\ge0}\abs{c_{n,k}}^2e^{ikh}=\hat\nu_h(-n).
\]
By \eqref{eq:col} the series converges absolutely, so $\Phi_n$ is continuous and, for every $k\ge0$,
\[
  \abs{c_{n,k}}^2=\frac1{2\pi}\int_{-\pi}^{\pi}\Phi_n(h)e^{-ikh}\,dh\le\frac1{2\pi}\int_{-\pi}^{\pi}\abs{\Phi_n(h)}\,dh .
\]
Taking the supremum over $k$ gives \eqref{eq:key}.
\end{proof}

\begin{proof}[Proof of Theorem~\ref{thm:A}]
By Proposition~\ref{prop:atoms}, $\nu_h$ has no atoms for all $h\in[-\pi,\pi]$ outside a finite set. For such $h$, with $\Phi_n$ as in the proof of Lemma~\ref{lem:key}, the Cauchy--Schwarz inequality and Lemma~\ref{lem:wiener} give
\[
  \frac1N\sum_{n=1}^N\abs{\Phi_n(h)}\le\left(\frac1N\sum_{n=1}^N\abs{\hat\nu_h(n)}^2\right)^{1/2}\longrightarrow0,\quad N\to\infty.
\]
The functions $h\mapsto\frac1N\sum_{n=1}^N\abs{\Phi_n(h)}$ are continuous and bounded by $1$, so by \eqref{eq:key} and dominated convergence,
\[
  \frac1N\sum_{n=1}^NM_n^2\le\frac1{2\pi}\int_{-\pi}^{\pi}\frac1N\sum_{n=1}^N\abs{\Phi_n(h)}\,dh\longrightarrow0 .
\]
By Lemma~\ref{lem:subseq} applied to $b_n=M_n^2$, there is an increasing sequence $(n_j)$ with $M_{n_j}\to0$. Let $1\le p<2$. By \eqref{eq:col} and \eqref{eq:elem} with $r=p$, applied to $x=(c_{n,k})_{k\ge0}$,
\[
  1=\sum_k\abs{c_{n,k}}^2\le M_n^{2-p}\sum_k\abs{c_{n,k}}^p=M_n^{2-p}\norm{\Theta^n}_p^p ,
\]
that is, $\norm{\Theta^n}_p\ge M_n^{-(2-p)/p}$, and the right-hand side tends to $\infty$ along $(n_j)$.
\end{proof}

\section{The rows}\label{sec:B}

\begin{theorem}\label{thm:B}
Let $\Theta$ be an inner function, $\Theta\ne\lambda z^m$, and assume that $\abs{\Theta'}<\infty$ on a measurable set $E\subset\T$ with $m(E)>0$. Then $C_\Theta$ is unbounded from $\ell^p_A$ to $\ell^\infty_A$ for every $2<p\le\infty$.
\end{theorem}

\begin{remark}\label{rem:compB}
For finite Blaschke products, Theorem~\ref{thm:B} is contained in \cite[Cor.~1.4]{CZ}, where it is obtained from precise estimates of the coefficients of $B^n$. Here we only use the Ces\`aro estimate of Theorem~\ref{thm:A}, a bound on the rows of the matrix of $C_\Theta$ (Lemma~\ref{lem:rows}), and the Julia--Carath\'eodory theorem (Lemma~\ref{lem:R}).
\end{remark}

Throughout this section $\Theta$ is a nonconstant inner function and $b=\Theta(0)$. From now on, $X\lesssim Y$ means that $X\le CY$ for an absolute constant $C$. We put
\[
  \beta=\frac{1-\abs b}{1+\abs b}\in(0,1].
\]
By the Schwarz--Pick lemma, $\abs{\Theta(z)}\le\frac{\abs z+\abs b}{1+\abs b\abs z}$, whence
\begin{equation}\label{eq:SP}
  1-\abs{\Theta(z)}\ \ge\ \frac{(1-\abs z)(1-\abs b)}{1+\abs b\abs z}\ \ge\ \beta(1-\abs z),\quad z\in\D.
\end{equation}
We use the rows of the matrix $(c_{n,k})$:
\[
  r_k:=\sum_{n\ge0}\abs{c_{n,k}}^2=\norm{C_\Theta^*z^k}_{H^2}^2,\qquad R(s):=\sum_{k\ge0}s^{2k}r_k,\quad 0<s<1,
\]
where $C_\Theta^*$ is the adjoint of $C_\Theta$ on $H^2$. In particular $r_k\le\norm{C_\Theta}^2_{H^2\to H^2}\le1/\beta$ \cite{Nordgren}.

\begin{lemma}\label{lem:R}
For $0<s<1$, we have
\[
  R(s)=\int_\T\frac{dm(\zeta)}{1-\abs{\Theta(s\zeta)}^2},\qquad\text{so that}\qquad J(s)=(1-s^2)R(s)\le\frac2\beta ,
\]
and
\[
  \lim_{s\to1}J(s)=\int_\T\frac{dm(\zeta)}{\abs{\Theta'(\zeta)}} .
\]
\end{lemma}

\begin{proof}
By Tonelli's theorem and Parseval's identity,
\[
  R(s)=\sum_{n\ge0}\sum_{k\ge0}\abs{c_{n,k}s^k}^2=\sum_{n\ge0}\int_\T\abs{\Theta(s\zeta)}^{2n}dm(\zeta)=\int_\T\frac{dm(\zeta)}{1-\abs{\Theta(s\zeta)}^2}.
\]
Fix $\zeta\in\T$. 
If $\abs{\Theta'(\zeta)}<\infty$, then $\frac{1-\abs{\Theta(s\zeta)}}{1-s}\to\abs{\Theta'(\zeta)}$ by \cite[Thm.~4.8 and (4.29)]{M}; in particular $\abs{\Theta(s\zeta)}\to1$, and the quotient tends to $\frac{1}{\abs{\Theta'(\zeta)}}$. If $\abs{\Theta'(\zeta)}=\infty$, the $\liminf$ in \eqref{eq:liminf} is infinite, so a fortiori $\frac{1-\abs{\Theta(s\zeta)}}{1-s}\to\infty$, and the quotient tends to $0$. By \eqref{eq:SP}, the quotient is bounded by $(1+s)/\beta\le2/\beta$. This gives $J(s)\le2/\beta$, and the limit follows by dominated convergence.
\end{proof}

\begin{lemma}\label{lem:rows}
Let $1<p\le\infty$ and $C:=\norm{C_\Theta}_{\ell^p_A\to\ell^\infty_A}$. Then
\[
  \norm{(c_{n,k})_{n\ge0}}_{\ell^{p'}}\le C\qquad\text{for every }k\ge0 .
\]
\end{lemma}

Here $C$ may be infinite, and $C\le\norm{C_\Theta}_{\ell^p_A\to\ell^p_A}$.

\begin{proof}
Assume $C<\infty$ and fix $k$ and $N$. For $f=\sum_{n\le N}x_nz^n$ we have $\widehat{f\circ \Theta}(k)=\sum_{n\le N}x_nc_{n,k}$, hence
\[
  \Big|\sum_{n\le N}x_nc_{n,k}\Big|\le C\,\norm x_{\ell^p}.
\]
Choose $x_n=\abs{c_{n,k}}^{p'-2}\,\overline{c_{n,k}}$. Then $\sum_{n\le N}x_nc_{n,k}=\sum_{n\le N}\abs{c_{n,k}}^{p'}=:S_N$ and $\norm x_{\ell^p}=S_N^{1/p}$ (for $p=\infty$, $p'=1$ and $\norm x_{\ell^\infty}\le1$). Hence $S_N\le CS_N^{1/p}$, i.e.\ $S_N^{1/p'}\le C$, and we let $N\to\infty$.
\end{proof}

For $K\ge0$ we consider the $\ell^2$ mass of the rectangle $\{0\le k\le K\}$ of the matrix:
\[
  m_n(K):=\sum_{k=0}^K\abs{c_{n,k}}^2\le1,\qquad R_K:=\sum_{k=0}^Kr_k=\sum_{n\ge0}m_n(K).
\]

\begin{proposition}\label{prop:rect}
Let $2<p\le\infty$ and $C:=\norm{C_\Theta}_{\ell^p_A\to\ell^\infty_A}<\infty$. Then for every $K\ge0$,
\[
  \sum_{n\ge0}\frac{m_n(K)}{M_n^{2-p'}}\le C^{p'}(K+1).
\]
\end{proposition}

\begin{proof}
Since $1\le p'<2$, \eqref{eq:elem} with $r=p'$ gives $\abs{c_{n,k}}^2\le M_n^{2-p'}\abs{c_{n,k}}^{p'}$, hence $$m_n(K)M_n^{-(2-p')}\le\sum_{k\le K}\abs{c_{n,k}}^{p'}.$$ We sum over $n$ and apply Lemma~\ref{lem:rows} to each $k\le K$.
\end{proof}

\begin{proof}[Proof of Theorem~\ref{thm:B}]
Suppose that $C=\norm{C_\Theta}_{\ell^p_A\to\ell^\infty_A}<\infty$ for some $2<p\le\infty$. We first show that $R_K/K\to0$. Fix $0<\varepsilon<1$, $\lambda>0$ and $K\ge2$, and split the sum $R_K=\sum_nm_n(K)$ according to the sets
\[
  N_1=\{n:M_n\le\varepsilon\},\quad N_2=\{n\le\lambda K:M_n>\varepsilon\},\quad N_3=\{n>\lambda K:M_n>\varepsilon\}.
\]
By Proposition~\ref{prop:rect},
\[
  \sum_{n\in N_1}m_n(K)\le\varepsilon^{2-p'}\sum_{n\ge0}\frac{m_n(K)}{M_n^{2-p'}}\le\varepsilon^{2-p'}C^{p'}(K+1).
\]
Since $m_n(K)\le1$,
\[
  \sum_{n\in N_2}m_n(K)\le \text{Card} (N_2)\le\varepsilon^{-2}\sum_{0\le n\le\lambda K}M_n^2 .
\]
For $N_3$ let $t=1-1/K$, so that $t^{-2K}\lesssim1$. By Parseval's identity and \eqref{eq:SP} in the form $\abs{\Theta(t\zeta)}\le1-\beta(1-t)=:\varrho$,
\[
  m_n(K)\le t^{-2K}\sum_{k\ge0}t^{2k}\abs{c_{n,k}}^2=t^{-2K}\int_\T\abs{\Theta(t\zeta)}^{2n}dm(\zeta)\lesssim\varrho^{2n},
\]
and since $1-\varrho^2\ge1-\varrho=\beta/K$ and $\varrho^{2\lambda K}\le e^{-2\beta\lambda}$,
\[
  \sum_{n\in N_3}m_n(K)\lesssim\sum_{n>\lambda K}\varrho^{2n}\le\frac{\varrho^{2\lambda K}}{1-\varrho^2}\le\frac K\beta\,e^{-2\beta\lambda}.
\]
We add the three estimates and divide by $K$. By Theorem~\ref{thm:A} (and $M_0\le1$), 
$$\frac1K\sum_{0\le n\le\lambda K}M_n^2\to0,\quad K\to\infty.$$ Hence
\[
  \limsup_{K\to\infty}\frac{R_K}K\lesssim\varepsilon^{2-p'}C^{p'}+\frac1\beta\,e^{-2\beta\lambda},
\]
and letting $\lambda\to\infty$ and then $\varepsilon\to0$ (recall $p'<2$) gives $R_K/K\to0$.

Since $0\le r_k\le1/\beta$, Lemma~\ref{lem:abel} with $\varepsilon_k=r_k$ and $x=s^2$ gives
\[J(s)=(1-s^2)\sum_ks^{2k}r_k\to0,\quad s\to1.
\]
On the other hand, since $\abs{\Theta'}<\infty$ on $E$ and $m(E)>0$, Lemma~\ref{lem:R} gives
\[
  \lim_{s\to1}J(s)=\int_\T\frac{dm}{\abs{\Theta'}}\ge\int_E\frac{dm}{\abs{\Theta'}}>0 ,
\]
which constitutes a contradiction.
\end{proof}

\section{Proof of Theorem~\ref{thm:main}}\label{sec:end}
\begin{itemize}
    \item[(a)] Let $1\le q<2$ and let $(n_j)$ be the sequence of Theorem~\ref{thm:A}. Then $\norm{z^{n_j}}_1=1$ while $\norm{C_\Theta z^{n_j}}_q=\norm{\Theta^{n_j}}_q\to\infty$, so $C_\Theta$ is unbounded from $\ell^1_A$ to $\ell^q_A$. Since $\norm f_p\le\norm f_1$, it is also unbounded from $\ell^p_A$ to $\ell^q_A$ for every $p$, in particular on $\ell^q_A$.
    \item[(b)] By Theorem~\ref{thm:B}, $C_\Theta$ is unbounded from $\ell^p_A$ to $\ell^\infty_A$, and a fortiori on $\ell^p_A$, because $\norm g_\infty\le\norm g_p$.
    \item[(c)]Let $f$ be a polynomial. Since $p\le2\le q$,
\[
  \norm{f\circ \Theta}_q\le\norm{f\circ \Theta}_2\le\norm{C_\Theta}_{H^2\to H^2}\norm f_2\le\norm{C_\Theta}_{H^2\to H^2}\norm f_p ,
\]
and $\norm{C_\Theta}^2_{H^2\to H^2}\le\frac{1+\abs{\Theta(0)}}{1-\abs{\Theta(0)}}$ \cite{Nordgren}; see also \cite{CM,Shapiro}.
\end{itemize}
Now assume that $\abs{\Theta'}<\infty$ on a set of positive measure, and let $1\le p,q\le\infty$.
\begin{itemize}
    \item[(i)] If $p\le2\le q$, $C_\Theta$ is bounded by (c).
    \item[(ii)] If $q<2$, $C_\Theta$ is unbounded from $\ell^p_A$ to $\ell^q_A$ by (a).
    \item[(iii)] If $p>2$, a bound $\norm{f\circ \Theta}_q\le C\norm f_p$ would give $\norm{f\circ \Theta}_\infty\le C\norm f_p$, which (b) excludes.
\end{itemize}
   Taking $q=p$ gives the last statement.


\hfill \qedsymbol

\section{Two examples with \texorpdfstring{$\abs{B'}=\infty$}{|B'| = infinity} on \texorpdfstring{$\T$}{T}}\label{sec:ex}

In this section we prove Theorem~\ref{thm:ex}. For an inner function $F$ we put
\[
  c_{n,k}(F)=\widehat{F^n}(k),\quad M_n(F)=\sup_{k\ge0}\abs{c_{n,k}(F)},\quad T_n(F;N)=\sum_{k\ge N}\abs{c_{n,k}(F)}^2,
\]
so that $c_{n,k}=c_{n,k}(\Theta)$ and $M_n=M_n(\Theta)$, and $\sum_k\abs{c_{n,k}(F)}^2=1$ by \eqref{eq:col}. For $0<\rho<1$, the argument of $\varphi_\rho$ on $\T$ satisfies
\begin{equation}\label{eq:arg}
  \frac{d}{d\theta}\arg\varphi_\rho(e^{i\theta})=P_\rho(\theta)=\frac{1-\rho^2}{\abs{1-\rho e^{i\theta}}^2}.
\end{equation}
The integers $N_\ell=2^{2^{2^\ell}}$ satisfy
\[
  N_{\ell+1}=N_\ell^{A_\ell},\quad A_\ell=2^{2^\ell},\qquad N_\ell\mid N_{\ell+1},\qquad \sum_{m\le\ell}N_m\le2N_\ell,
\]
and $N_\ell^{16}\le N_{\ell+1}$ for $\ell\ge2$. We write $\rho_\ell=1-\varepsilon_\ell$, so that $B=z\prod_\ell\varphi_{\rho_\ell}(z^{N_\ell})$ in \eqref{eq:Bex}, and
\[
  B_{\le L}(z)=z\prod_{\ell\le L}\varphi_{\rho_\ell}(z^{N_\ell}).
\]

The following lemmas will be needed to proof Theorem ~\ref{thm:ex}.
\begin{lemma}\label{lem:struct}
If $\sum_\ell\varepsilon_\ell<\infty$ and $\sum_\ell N_\ell\varepsilon_\ell=\infty$, then $B$ is a Blaschke product, $\abs{B'}=\infty$ at every point of $\T$, and $M_n(B)\le\liminf_{L\to\infty}M_n(B_{\le L})$ for every $n$.
\end{lemma}

\begin{proof}
Since
\[
  \abs{1-\varphi_\rho(w)}=\frac{(1-\rho)\abs{1+w}}{\abs{1-\rho w}}\le\frac{2(1-\rho)}{1-\abs w},\quad w\in\D,
\]
the product converges locally uniformly on $\D$, and $c_{n,k}(B_{\le L})\to c_{n,k}(B)$. The $N_\ell$ zeros $\alpha$ of level $\ell$ satisfy $\alpha^{N_\ell}=\rho_\ell$, so $1-\abs\alpha\le-\log\rho_\ell/N_\ell\le2\varepsilon_\ell/N_\ell$, and 
$$\sum_\alpha(1-\abs\alpha)\le2\sum_\ell\varepsilon_\ell<\infty.$$ For $\zeta\in\T$, both sides of
\[
  \sum_{\alpha^{N_\ell}=\rho_\ell}\frac{1-\abs\alpha^2}{\abs{\zeta-\alpha}^2}=\frac{N_\ell(1-\rho_\ell^2)}{\abs{1-\rho_\ell\zeta^{N_\ell}}^2}\ \ge\ \frac{N_\ell\varepsilon_\ell}2
\]
are the derivative of $\arg\varphi_{\rho_\ell}(\zeta^{N_\ell})$. Hence the sum over all the zeros diverges, and $\abs{B'(\zeta)}=\infty$ by Frostman's criterion \cite[Thm.~7.14]{M}.
\end{proof}

Both $B_1$ and $B_2$ satisfy the hypotheses of Lemma~\ref{lem:struct}, since $N_\ell2^{-\ell}\to\infty$ and $N_\ell\cdot N_\ell^{-1}=1$.

\begin{lemma}[van der Corput {\cite[Ch.~V, \S4]{Zyg}}]\label{lem:vdc}
Let $H$ be a real $C^2$ function on $[a,b]$ such that $H'$ is monotone and $\abs{H'}\ge\eta>0$. Then
\[
  \Big|\int_a^be^{inH(\theta)}\,d\theta\Big|\le\frac2{n\eta},\quad n\ge1.
\]
\end{lemma}

\begin{proof}
Since $H'$ has a constant sign and $1/H'$ is monotone. Integrating by parts in $\int_a^b\frac1{inH'}\,d(e^{inH})$,
\[
  \left|\int_a^be^{inH}d\theta\right|\le\frac1n\Big(\frac1{\abs{H'(a)}}+\frac1{\abs{H'(b)}}+\Big|\frac1{H'(b)}-\frac1{H'(a)}\Big|\Big)\le\frac2{n\eta}.
\]
\end{proof}

For $\frac34\le\rho<1$ and $\varepsilon=1-\rho$ we put
\[
  Q(t)=\abs{1-\rho e^{it}}^2=\varepsilon^2+4\rho\sin^2\frac t2,\qquad q=\frac{1+\rho}Q,
\]
so that $P_\rho=\varepsilon q$ and
\[
  q'(t)=-\frac{2\rho(1+\rho)\sin t}{Q(t)^2}.
\]
We use three elementary facts.
\begin{enumerate}[label=\textup{(\alph*)}]
\item Since $Q\ge\varepsilon^2$ and $Q\ge3\sin^2\frac t2$, we have $Q^2\gtrsim\varepsilon^3\abs{\sin\frac t2}$, hence $\abs{q'}\lesssim\varepsilon^{-3}$.
\item Since $Q\le5$, we have $\abs{q'(t)}\gtrsim\abs{\sin t}$; moreover $q'$ has the sign of $-\sin t$, so $q$ is decreasing on $[0,\pi]$ and increasing on $[\pi,2\pi]$.
\item If $\abs{q-c}<\eta$ on an interval $[a,b]\subset[0,\pi]$, then by (b), we get
$$\eta\gtrsim\cos a-\cos b\ge2\sin^2\frac{b-a}2\gtrsim(b-a)^2.$$
Hence
\begin{equation}\label{eq:qlevel}
  m\{t:\abs{q(t)-c}<\eta\}\lesssim\sqrt\eta,\quad c\in\mathbb R,\ \eta>0.
\end{equation}
\end{enumerate}

\begin{lemma}\label{lem:one}
If $\frac34\le\rho<1$, then
\[
  M_n(\varphi_\rho)\lesssim\big(n(1-\rho)\big)^{-1/3},\quad n\ge1.
\]
\end{lemma}

\begin{proof}
Let $\varepsilon=1-\rho$ and $\varphi_\rho(e^{i\theta})=e^{i\chi(\theta)}$, so that $\chi'=\varepsilon q$ by \eqref{eq:arg}. Fix $k\ge0$. Then
\[
  c_{n,k}(\varphi_\rho)=\frac1{2\pi}\int_0^{2\pi}e^{iH(\theta)}\,d\theta,\]
  where 
  \[ H=n\chi-k\theta,\qquad H'=n\Big(\varepsilon q-\frac kn\Big).
\]
Let $\eta>0$. By \eqref{eq:qlevel}, the set $U=\{\abs{\varepsilon q-\frac kn}<\eta\}$ has measure $\lesssim\sqrt{\eta/\varepsilon}$, and by (b), $\T\setminus U$ consists of at most four intervals on which $H'$ is monotone and $\abs{H'}\ge n\eta$. By Lemma~\ref{lem:vdc},
\[
  \abs{c_{n,k}(\varphi_\rho)}\lesssim\sqrt{\frac\eta\varepsilon}+\frac1{n\eta}.
\]
With $\eta=\varepsilon(n\varepsilon)^{-2/3}$ both terms are equal to $(n\varepsilon)^{-1/3}$.
\end{proof}

\begin{lemma}\label{lem:glue}
Let $F,G$ be inner, $N\ge1$ and $\Theta=F\cdot G(z^N)$. Then
\begin{equation}\label{eq:glue}
  M_n(\Theta)\le M_n(F)\,M_n(G)+T_n(F;N)^{1/2},\quad n\ge0.
\end{equation}
If moreover $F=z\prod_{m\in I}\varphi_{\rho_m}(z^{N_m})$ with $I$ finite and $\varepsilon_m=1-\rho_m\le\frac12$, then
\begin{equation}\label{eq:tail}
  T_n(F;N)\lesssim\exp\Big(-\frac N{16\,n\Lambda}\Big),
\end{equation}
where $\Lambda=\sum_{m\in I}\frac{N_m}{\varepsilon_m}.$
\end{lemma}

\begin{proof}
Let $f_k=c_{n,k}(F)$ and $g_j=c_{n,j}(G)$. For $k=qN+r$ with $0\le r<N$, the $k$-th coefficient of $F^n\,G^n(z^N)$ is
\[
  c_{n,k}(\Theta)=g_qf_r+\sum_{j<q}g_jf_{(q-j)N+r}.
\]
The first term is at most $M_n(G)M_n(F)$. The indices $(q-j)N+r$ are distinct and $\ge N$, so by the Cauchy--Schwarz inequality and $\sum_j\abs{g_j}^2=1$, the sum is at most $T_n(F;N)^{1/2}$. This proves \eqref{eq:glue}.

For \eqref{eq:tail}, let $y=\frac1{16n\Lambda}$ and $R=e^y$. Then $x_m:=R^{N_m}-1\le2N_my\le\varepsilon_m/8$, so $F$ is analytic on $\abs z\le R$ and, for $\abs w=1+x_m$,
\[
  \abs{\varphi_{\rho_m}(w)}\le\frac{\varepsilon_m+x_m}{\varepsilon_m-x_m}\le1+\frac{3x_m}{\varepsilon_m}\le e^{6N_my/\varepsilon_m}.
\]
Hence $$\abs{F^n}^2\le e^{2ny+12ny\Lambda}\le e,\quad  \abs z=R.$$ By Parseval's identity on this circle, $\sum_k\abs{c_{n,k}(F)}^2R^{2k}\le e$, and therefore
\[
  T_n(F;N)\le e\,R^{-2N}=e\,e^{-2Ny}.
\]
\end{proof}

\subsection{\texorpdfstring{The product $B_1$}{The product B1}}

\begin{proposition}\label{prop:B1}
$M_n(B_1)\lesssim n^{-2}$. In particular $\sum_nM_n(B_1)<\infty$.
\end{proposition}

\begin{proof}
Here $\varepsilon_\ell=2^{-\ell}$, so $\sum_{m<\ell}N_m/\varepsilon_m\le2^\ell N_{\ell-1}$. By Lemma~\ref{lem:glue} with $F=B_{1,\le\ell-1}$, $G=\varphi_{\rho_\ell}$ and $N=N_\ell$,
\begin{equation}\label{eq:rec}
    M_n(B_{1,\le\ell})\le M_n(\varphi_{\rho_\ell})\,M_n(B_{1,\le\ell-1})+e_\ell(n),
\end{equation}
and 
\begin{equation}
    e_\ell(n)\lesssim\exp\Big(-\frac{N_\ell}{32\cdot2^\ell\,n\,N_{\ell-1}}\Big).
\end{equation}
Let $\ell_0$ be the least $\ell$ with $N_\ell\ge n$; then $\ell_0\lesssim\log\log\log n$. For $\ell>\ell_0$ we have $N_{\ell-1}\ge n$ and $N_\ell\ge N_{\ell-1}^{16}$, so the exponent in $e_\ell(n)$ is at least $N_{\ell-1}^{14}/(32\cdot2^\ell)\ge n+\ell$, and $\sum_{\ell>\ell_0}e_\ell(n)\lesssim e^{-n}$. Iterating \eqref{eq:rec} for $\ell>\ell_0$, with $M_n\le1$, and letting $L\to\infty$ by Lemma~\ref{lem:struct}, we get
\[
  M_n(B_1)\le\prod_{\ell>\ell_0}M_n(\varphi_{\rho_\ell})+O(e^{-n}).
\]
By Lemma~\ref{lem:one}, $M_n(\varphi_{\rho_\ell})\lesssim(n2^{-\ell})^{-1/3}$ for $\ell\ge2$, so $M_n(\varphi_{\rho_\ell})\le\frac18$ as soon as $2^\ell\le n/C$. There are at least $\log_2n-O(\log\log\log n)\ge\frac23\log_2n$ such indices $\ell>\ell_0$, hence
\[
  M_n(B_1)\le8^{-\frac23\log_2n}+O(e^{-n})\lesssim n^{-2}.
\]
\end{proof}

\begin{proof}[Proof of Theorem~\ref{thm:ex}\,(i)]
Let $S=\sum_nM_n(B_1)<\infty$. For a bounded sequence $(x_n)$ and $f=\sum_nx_nz^n$, the series $f\circ B_1=\sum_nx_nB_1^n$ converges uniformly on each circle $\abs z=r<1$, so
\[
  \widehat{f\circ B_1}(k)=\sum_{n\ge0}x_n\,c_{n,k}(B_1),\]
  and consequently \[\norm{f\circ B_1}_\infty\le S\,\norm f_\infty.
\]
Moreover $\norm{f\circ B_1}_2=\norm f_2$, since $B_1$ is inner and $B_1(0)=0$. The Riesz--Thorin theorem \cite[Ch.~XII, \S1]{Zyg} and Fatou's lemma give
\[
  \norm{f\circ B_1}_p\le S^{1-2/p}\norm f_p,\quad 2\le p\le\infty.
\]

Now let $2<p\le\infty$. For $N\ge1$, the operator $T_Nf=\sum_{n\le N}x_nB_1^n$ has rank at most $N+1$, and $$(C_{B_1}-T_N)f=\sum_{n>N}x_nB_1^n.$$ The same argument, with $S$ replaced by $S_N=\sum_{n>N}M_n(B_1)$, gives
\[
  \norm{C_{B_1}-T_N}_{\ell^p_A\to\ell^p_A}\le S_N^{1-2/p}\longrightarrow0,\qquad N\to\infty .
\]
Thus $C_{B_1}$ is a limit in norm of finite rank operators, hence compact on $\ell^p_A$.
\end{proof}

\subsection{\texorpdfstring{The product $B_2$}{The product B2}}

Here $\varepsilon_\ell=1/N_\ell$. Since $N_\ell\varepsilon_\ell=1$, \eqref{eq:arg} shows that the argument $\psi_L$ of $B_{2,\le L}$ on $\T$ satisfies
\begin{equation}\label{eq:psiL}
  \psi_L'(\theta)=q_L(N_L\theta)+R_L(\theta),
\end{equation}
where 
\[
R_L(\theta)=1+\sum_{\ell<L}q_\ell(N_\ell\theta),
\]
and where $q_\ell$ is $q$ for $\rho=\rho_\ell$. By (a), for $L\ge3$,
\begin{equation}\label{eq:Rprime}
  \abs{R_L'}\lesssim\sum_{\ell<L}N_\ell\cdot N_\ell^3\lesssim N_{L-1}^4\le N_L^{1/2}.
\end{equation}

\begin{lemma}\label{lem:FL}
For $L\ge1$ and $n\ge1$,
\[
  M_n(B_{2,\le L})\lesssim N_L^{-1/8}+\frac{N_L^{5/4}}n .
\]
\end{lemma}

\begin{proof}
We may assume that $N_L$ is large. Let $\psi=\psi_L$, and split $\T$ into the $N_L$ arcs $I_j$ of length $2\pi/N_L$; on $I_j$ put $t=N_L\theta-2\pi j\in[0,2\pi)$.

\emph{Monotonicity of $\psi'$.} By \eqref{eq:psiL}, $\psi''=N_Lq_L'(t)+R_L'$. Let $E=\{\theta:\abs{\sin N_L\theta}\le CN_L^{-1/2}\}$, so that $m(E)\lesssim N_L^{-1/2}$. Off $E$, by (b) and \eqref{eq:Rprime}, $N_L\abs{q_L'(t)}>\abs{R_L'}$, so $\psi''$ has the sign of $-\sin t$. Thus $\T\setminus E$ is the union of $2N_L$ intervals on which $\psi'$ is monotone.

\emph{Sublevel sets of $\psi'$.} Let $\eta\ge CN_L^{-1/2}$ and $y\in\mathbb R$. By \eqref{eq:Rprime}, $R_L$ varies by at most $\eta$ on each $I_j$, so that
\[
  \{\theta\in I_j:\abs{\psi'(\theta)-y}<\eta\}\subset\{\theta\in I_j:\abs{q_L(t)-c_j}<2\eta\}
\]
for some $c_j$. By \eqref{eq:qlevel} this set has measure $\lesssim\sqrt\eta/N_L$, and summing over $j$,
\[
  m\{\theta:\abs{\psi'(\theta)-y}<\eta\}\lesssim\sqrt\eta .
\]

\emph{Van der Corput.} Fix $k$, put $y=k/n$, and write
\[
  c_{n,k}(B_{2,\le L})=\frac1{2\pi}\int_0^{2\pi}e^{i(n\psi(\theta)-k\theta)}\,d\theta .
\]
On each of the $2N_L$ intervals of $\T\setminus E$, the set $\{\abs{\psi'-y}\ge\eta\}$ is the union of at most two intervals on which $(n\psi-k\theta)'$ is monotone and has modulus $\ge n\eta$. By Lemma~\ref{lem:vdc},
\[
  \abs{c_{n,k}(B_{2,\le L})}\lesssim m(E)+\sqrt\eta+\frac{N_L}{n\eta}.
\]
We take $\eta=N_L^{-1/4}$.
\end{proof}

\begin{proposition}\label{prop:B2}
For $\ell\ge2$ and $N_\ell^2\le n\le N_{\ell+1}^{1/2}$,
\[
  M_n(B_2)\lesssim N_\ell^{-1/8}.
\]
\end{proposition}

\begin{proof}
Let $N=N_{\ell+1}$. Then $B_2=F\cdot G(z^N)$ with $F=B_{2,\le\ell}$ and $G$ inner, so by \eqref{eq:glue},
\[
  M_n(B_2)\le M_n(F)+T_n(F;N)^{1/2}.
\]
By Lemma~\ref{lem:FL} and $n\ge N_\ell^2$, $M_n(F)\lesssim N_\ell^{-1/8}$. In \eqref{eq:tail}, $\Lambda=\sum_{m\le\ell}N_m^2\le2N_\ell^2\le2N_{\ell+1}^{1/4}$ and $n\le N_{\ell+1}^{1/2}$, consequently 
$$T_n(F;N)\lesssim\exp(-N_{\ell+1}^{1/4}/32)\lesssim N_\ell^{-1/4}.$$
\end{proof}

\begin{lemma}\label{lem:low}
There is an absolute constant $c>0$ such that, for $\ell\ge2$ and $K=N_\ell^3$, the quantity $m_n(K)$ of Section~\ref{sec:B} for $\Theta=B_2$ satisfies
\[
  m_n(K)=\sum_{k\le K}\abs{c_{n,k}(B_2)}^2\ \ge\ \frac14,\quad n\le\frac{cK}{\ell^3}.
\]
\end{lemma}

\begin{proof}
Let $t=1-\frac2K$, $\zeta=e^{i\theta}$ and $w_j=(t\zeta)^{N_j}$. Since $1-\prod_nx_n\le\sum_n(1-x_n)$ for $x_n\in[0,1]$, and
\[
  1-\abs{\varphi_\rho(w)}^2=\frac{(1-\rho^2)(1-\abs w^2)}{\abs{1-\rho w}^2},
\]
we estimate $1-\abs{B_2(t\zeta)}^2$ factor by factor:
\begin{itemize}[leftmargin=*]
\item the factor $z$ gives $1-t^2\lesssim1/K$;
\item for $j\le\ell$, $\abs{w_j}\ge\frac12$, $1-\abs{w_j}^2\lesssim N_j/K$ and $\abs{1-\rho_jw_j}\gtrsim\abs{\sin\frac{N_j\theta}2}$, so the level $j$ gives $\lesssim K^{-1}\sin^{-2}\frac{N_j\theta}2$;
\item for $j>\ell$, $N_j\ge K$, so $\abs{w_j}\le e^{-2}$ and the level $j$ gives $\lesssim1/N_j$, with $\sum_{j>\ell}1/N_j\lesssim1/K$.
\end{itemize}
The set $E=\{\theta:\abs{\sin\frac{N_j\theta}2}\ge\frac1{4\ell}\text{ for }j\le\ell\}$ has measure at least $1-\ell\cdot\frac1{4\ell}=\frac34$, and on $E$
\[
  1-\abs{B_2(t\zeta)}^2\le\frac{C_0\ell^3}K .
\]
Let $c=1/(2C_0)$ and $n\le cK/\ell^3$. By Bernoulli's inequality, $\abs{B_2(t\zeta)}^{2n}\ge\frac12$ on $E$. By Parseval's identity on $\abs z=t$,
\[
  \frac38\le\int_\T\abs{B_2(t\zeta)}^{2n}\,dm(\zeta)=\sum_{k\ge0}\abs{c_{n,k}(B_2)}^2t^{2k}\le m_n(K)+t^{2K}\le m_n(K)+e^{-4},
\]
so that $m_n(K)\ge\frac38-e^{-4}\ge\frac14$.
\end{proof}

\begin{proof}[Proof of Theorem~\ref{thm:ex}\,(ii)]
Suppose that $C=\norm{C_{B_2}}_{\ell^p_A\to\ell^\infty_A}<\infty$ for some $2<p\le\infty$, so that $1\le p'<2$. Let $\ell$ be large, $K=N_\ell^3$, and
\[
  I=\Big\{n:\ N_\ell^2\le n\le\frac{cK}{\ell^3}\Big\}.
\]
Then $\mathrm{Card}(I)\gtrsim K/\ell^3$ and $I\subset[N_\ell^2,N_{\ell+1}^{1/2}]$, so that, for $n\in I$, Proposition~\ref{prop:B2} and Lemma~\ref{lem:low} give $M_n(B_2)\lesssim N_\ell^{-1/8}$ and $m_n(K)\ge\frac14$. By Proposition~\ref{prop:rect},
\[
  C^{p'}(K+1)\ge\sum_{n\in I}\frac{m_n(K)}{M_n(B_2)^{2-p'}}\gtrsim\frac K{\ell^3}\,N_\ell^{(2-p')/8}.
\]
Hence $N_\ell^{(2-p')/8}\lesssim\ell^3$, with a constant depending on $p$ and $C$, which is false for $\ell$ large. Thus $C_{B_2}$ is unbounded from $\ell^p_A$ to $\ell^\infty_A$, and a fortiori on $\ell^p_A$.
\end{proof}

\subsection*{Declaration of generative AI assistance}
During the preparation of this work, the author used Claude (Anthropic) as an assistant for drafting and revising the \LaTeX{} text, for checking computations and examples, and for a preliminary search of the literature. The authors reviewed and edited all of the content, verified the mathematical statements and proofs, and take full responsibility for the content of this note.

\end{document}